\documentclass[capitalize,nameinlink,noabbrev]{siamart251216}
\usepackage{mdframed}
\usepackage[dvipsnames]{xcolor}
\usepackage{mathtools}
\usepackage{graphicx}
\usepackage[bb=boondox, bbscaled=1.06,cal=euler,scr=boondoxo,scrscaled=1.04,frak=euler,frakscaled=1.05]{mathalpha}
\usepackage{algpseudocode}
\usepackage{comment}
\usepackage{textcomp}

\newcommand{\Input}{\textbf{Input: }}

\newtheorem{claim}[theorem]{Claim} 
\newtheorem{remark}{Remark}
\usepackage{cleveref}

\usepackage{bbm,color}

\def\R{\mathbbm{R}}

\def\deg{d}         % degree of the polynomial filter
\def\MaxPof{\text{{\it MaxP\kern-1pt o\kern-.25pt f}}}
\def\EatDot#1{}  % Hack to fix a bibliography glitch; from https://tex.stackexchange.com/questions/152892

\mathcode`\@="8000
{\catcode`\@=\active \gdef@{\mkern1mu}} % See page 641 of Knuth's "Digital Typography"

\begin{document}

\title{ Polynomial Preconditioned Golub-Kahan \\ Iteration for Singular Values  }

\author{Hayden Henson\footnotemark[3] \and  Kingsley Michael\footnotemark[2]  \and Ronald B. Morgan\footnotemark[2] }

\maketitle

\renewcommand{\thefootnote}{\fnsymbol{footnote}}
%\footnotetext[1]{Grant information}
\footnotetext[2]{Department of Mathematics, Baylor University, Waco, TX 76798-7328\\ ({\tt Kingsley\_Michael1@baylor.edu}, {\tt Ronald\_Morgan@baylor.edu}). }
\footnotetext[3]{Department of Chemistry, Physics, \& Mathematics, Georgia College and State University, Milledgeville, GA 31061-0490 \\ ({\tt Hayden.Henson@gcsu.edu}). }

\renewcommand{\thefootnote}{\arabic{footnote}}

\begin{abstract}
The Golub-Kahan iteration is modified so that polynomial preconditioning can be added.  A polynomial from the GMRES linear equations solver is used to find small singular values.  These values are separated out from the rest of the spectrum which gives faster convergence, avoids restarting, reduces computational time and dramatically cuts dot products.   Polynomial preconditioning of Golub-Kahan iteration requires a careful implementation with an inner product based on a polynomial of $A^TA$.  A shortcut residual norm formula is derived so that convergence can be monitored during the iteration.  For large singular values, a Chebyshev polynomial is implemented that separates out those values.  
\end{abstract}

\begin{keywords}
polynomial preconditioning, singular value decomposition, Golub-Kahan
\end{keywords}

\begin{AMS}
15A18, 65F8
\end{AMS}

\pagestyle{myheadings}
\thispagestyle{plain}
\markboth{H. HENSON, K. MICHAEL and R. B. MORGAN}{POLYNOMIAL PRECONDITIONED GOLUB-KAHAN}

\section{Introduction}

The Golub-Kahan iteration~\cite{GK65} is the basis of standard methods for  both solving large least squares problems and computing singular values and singular vectors. 
Here we add polynomial preconditioning to Golub-Kahan and use it for singular value computation.  This polynomial preconditioning can give a substantial improvement especially for finding difficult small singular values. Also, it significantly reduces vector operations such as dot products.
 
Singular values and vectors have many applications in science and data analysis.  They are used for low-rank approximation and image compression; see for example~\cite{AnPa76} and \cite[Section 3.2.3]{demmel97book}.  Other applications are total least squares~\cite{BjHeMa00}, signal processing~\cite{VaDeSw93}, control~\cite{ElHe91}, and the computation of pseudospectra~\cite{Tr99,BrHi96}.  Sometimes the small singular values are the important ones.  This is especially for ill-conditioned and discrete ill-posed problems, where they are closely associated with sensitivity to perturbations and the need for regularization to remove noise from signal processing and image processing~\cite{Ha98,VaDeSw93}.  Small singular values and their vectors are also useful in quantum chromodynamics physics where the trace of the inverse of a large matrix is computed with deflated Monte Carlo~\cite{QCDsubtr,QCDsubtr2,GaStOr,MultPolyMonteCarlo}.  

Polynomial preconditioning can be very effective for the Arnoldi method for large eigenvalue problems~\cite{PPArn,PPInd}.  More work is done per iteration with polynomial preconditioning so there are less iterations and less orthogonalization.  Also, Arnoldi generally needs to be restarted which slows the convergence.  Since polynomial preconditioning reduces restarting, it can improve convergence.  

Golub-Kahan for singular values may also need restarting due to limited storage for the subspaces needed to construct singular vectors.  
There are two problems with this restarting.  It can dramatically slow convergence for difficult singular values.  Also, restarting generally introduces enough roundoff error that expensive reorthogonalization is needed. 
Computing singular values with Golub-Kahan iteration means dealing with the spectrum of $A^TA$ for which eigenvalues are squares of the singular values of A.  So the small values are compressed relative to the rest of the spectrum.  Therefore,  small singular values are often especially difficult to compute. 

The fact that restarted Golub-Kahan can be slow at finding small singular values motivates the method in this paper.  Polynomial preconditioning is used to avoid restarting.  The polynomial changes the spectrum to make the desired eigenvalues stand out better from the others.  This both improves convergence and reduces the need for reorthogonalization.  

We present a new way of implementing Golub-Kahan in order to incorporate a polynomial.  The right set of vectors is orthogonalized with respect to an inner-product involving a polynomial of $A^TA$.
This polynomial is found from the GMRES method~\cite{SaSc} using the approach in~\cite{PPArn,PPGStable}.  
The polynomial is implemented with roots of the GMRES residual polynomial which allows for stability control by adding extra copies of outstanding roots.  
Polynomial preconditioning gives remarkable improvement for finding difficult small singular values and vectors.  
A different polynomial is used for large singular values.  This polynomial is derived with Chebyshev formulas instead of GMRES, however it is implemented with roots like the polynomial from GMRES.

Section 2 has some review of the Golub-Kahan iteration and polynomial preconditioning.  The new method, polynomial preconditioned Golub-Kahan iteration, is in Section 3 along with justification.  A shortcut residual norm is given for monitoring convergence during the iteration.  Section 4 has testing for computing small singular values.  Large singular values are addressed in Section 5 with the Chebyshev type polynomial.

\section{Review}

\subsection{Computing singular values}

Much work has been done on computing extremal singular triplets of large sparse matrices.  Some of the many references are~\cite{Be92,CuWiLa83,GoVa00,La98,JiNi10,WuSt15}.  Some restarted Lanczos and Golub-Kahan methods are \cite{So92,BaCaRe03,KoBeGa04,BaRe05,Stoll12}.  Jacobi--Davidson methods are in \cite{FoSlVa98,Ho01,Ho04}. 
We next focus on the Golub-Kahan iteration including restarting.

%\noindent I found a more recent paper \cite{WuSt15} that develops a preconditioned hybrid method that switches between eigenvalue formulations associated with $A^TA$ and the augmented matrix $B=[0\, A^T; A\, 0]$.
%This paper \cite{JiNi10} explains why ordinary Ritz approximations naturally favor large singular values and why harmonic extraction is more appropriate for small singular values. They then show thateven harmonic Ritz approximations may behave irregularly or miss desired singular values when the matrix is nearly rank deficient.

\subsection{Golub--Kahan Bidiagonalization for singular values} 

%Let $A\in \mathbb{R}^{\ell\times n}.$ Since the right and left singular vectors of $A$ are eigenvectors of $A^TA$ and $AA^T$, respectively, singular values may in principle be computed by applying a symmetric eigensolver to either matrix. However, explicitly forming $A^TA$ or $AA^T$ can destroy sparsity, and the associated eigenvalues are the squared singular values, $\sigma^2_i$.  Thus the small values can be clustered together.
%In particular, the condition number of $A^TA$ is the square of the condition number of $A$, which further clusters small singular values and reduces their relative separation.  

Golub and Kahan introduced bidiagonalization as a way to find the entire singular value decomposition of a matrix~\cite{GK65}.  However, now it is generally viewed as an iterative method for large matrices.  The procedure admits a short--recurrence implementation involving only matrix--vector products with $A$ and $A^T$.  It can both find singular values and solve least squares problems~\cite{PaSaLSQR}.  It is closely related to the symmetric Lanczos process applied to $A^TA$ \cite{Paige74,BaDeDoRuVa00}.  We next discuss the version of Golub-Kahan (GK) iteration that leads to a lower bidiagonal matrix. 

With a starting vector $b$, the recurrence is
% \begin{align*}
\begin{center}
    $\beta_1w_1=b, \quad \alpha_1z_1 = A^Tw_1,$
\begin{equation}\label{eq: GKB}
 \begin{rcases}
    \beta_{j+1}w_{j+1} = Az_j-\alpha_j w_j,
        \\
\alpha_{j+1}z_{j+1} = A^Tw_{j+1}-\beta_{j+1}z_j,
\end{rcases}, j=1,2\ldots,  
\end{equation}
\end{center}
% \vspace{.07in }  
The scalars $\alpha_j\geq 0$ and $\beta_{j+1}\geq 0$ are chosen so that
$\|w_j\|_2=\|z_j\|_2=1.$ In exact arithmetic the vectors $w_i, z_i$ are orthonormal. The recursion can be summarized as the following algorithm.   Note that reorthogonalization can be added to this algorithm~\cite{SiZh,BaGK13}.

\begin{algorithm}[H]
    \caption{GK Procedure}
    \Input  $A \in \mathbb{R}^{\ell\times n}$, Starting vector $b \in \mathbb{R}^\ell$. %of unit 2-norm.
    \hspace*{\algorithmicindent}
    \begin{algorithmic}[1]
        \State $\beta_1=\|b\|_2, \ \  w_1= b/\beta_1 $
        \State $\hat{z}_1=A^Tw_1$
        \State $ \alpha_1=\|\hat{z}_1\|_2, \ \  z_1=\hat{z}_1/\alpha_1, \ \ B(1,1) = \alpha_1  $
            \For{$j=1,2,\ldots$}
                    \State $\hat{w}_{j+1}=Az_j-\alpha_j w_j$
                    \State $\beta_{j+1}=\|\hat{w}_{j+1}\|_2, \quad B(j+1,j) = \beta_{j+1} $
                    \State $w_{j+1}=\hat{w}_{j+1}/\beta_{j+1}$
                    \State $\hat{z}_{j+1}=A^Tw_{j+1}-\beta_{j+1}z_j$
                    \State $\alpha_{j+1}=\|\hat{z}_{j+1}\|_2, \quad B(j+1,j+1) = \alpha_{j+1}   $
                    \State $z_{j+1}=\hat{z}_{j+1}/\alpha_{j+1}$
                    % \State $$
                    % \State $$
                    % \State $$
            \EndFor
                % \State $y = y + (1/\theta_d)*prod$
    \end{algorithmic}
    \label{Alg:GKB}
\end{algorithm}

After $m$ iterations, letting 
$$W_{m+1}\equiv [w_1, w_2,\ldots, w_{m+1}],\qquad Z_m\equiv [z_1, z_2, \ldots, z_m],$$
then the recurrence relations (\ref{eq: GKB}) may be written as \begin{align*}
    AZ_m&=W_{m+1}B_{m+1,m},\\
    A^TW_{m+1}&=Z_kB_{m+1,m}^T+\alpha_{m+1}z_{m+1}e^T_{m+1}
\end{align*}
where $$B_{m+1,m}\equiv \left[\begin{array}{ccccc}
   \alpha_1  & & & \\
   \beta_2  & \alpha_2 & &\\
   & \beta_3 & \ddots &\\
   & & \ddots & \alpha_m\\
   & & &\beta_{m+1}
\end{array}\right]$$ is lower bidiagonal.

The singular values and singular vectors of $B_{m+1,m}$ can be used to obtain approximations to the corresponding singular triplets of $A$ \cite{BaRe05,Stoll12}.  Right singular vectors are combinations of the $z_j$ vectors and left singular vectors are formed from the $w_j$'s. 

The connection with symmetric Lanczos follows from these relations. Multiplying the first relation by $A^T$ and using the second gives $$A^TA Z_m = Z_m T_m+\alpha_{m+1}\beta_{m+1}z_{m+1}e_m^T, \quad T_m=B_{m+1,m}^TB_{m+1,m}.$$ Since $T_k$ is symmetric tridiagonal, this is precisely a Lanczos decomposition for $A^TA$. Hence Golub--Kahan bidiagonalization may be viewed as a factorized implementation of the Lanczos process for $A^TA$ \cite{Paige74,BaDeDoRuVa00}. This factorized form is particularly attractive for singular value computations. 
%The benefit is not that a bidiagonal matrix is intrinsically better conditioned than a tridiagonal matrix. Rather, 
Golub--Kahan bidiagonalization works with $A$ and $A^T$ and forms a bidiagonal instead of working explicitly with $A^TA$ and the tridiagonal.

For singular value computations, the Golub-Kahan iteration may need restarting because of limited storage or to reduce reorthogonalization if that is used.
Algorithm~\ref{Alg:GKrest} has one cycle (after the first) of the version of restarted Golub-Kahan that is used for comparison in the tests in this paper.  The first cycle is started as in Algorithm~\ref{Alg:GKB}.  The $U$ and $V$ matrices that are formed contain the approximate left and right singular vectors at the end of the cycle.  The singular values are in $S$.  These can be evaluated for convergence at the end of each cycle.  The m in GK(m,k) gives the size that the subspaces are built out to, while k is the size they are contracted to at the restart.

\begin{algorithm}[H]
    \caption{One Cycle of Restarted GK(m,k)}
    %\Input  $A \in \mathbb{R}^{m\times n}$, Starting vector $b \in \mathbb{R}^m$. %of unit 2-norm.
    \hspace*{\algorithmicindent}
    \begin{algorithmic}[1]
  %      \State $\beta_1=\|b\|_2, \, \beta_1w_1=b$
  %      \State $\hat{z}_1=A^Tw_1$
  %      \State $ \alpha_1=\|\hat{z}_1\|_2, \quad z_1=\hat{z}_1/\alpha_1$
            \For{$j=k+1,2,\ldots$, m}
                    \State $\hat{w}_{j+1}=Az_j-\alpha_j w_j$
                    \State $\beta_{j+1}=\|\hat{w}_{j+1}\|_2,  \quad B(j+1,j) = \beta_{j+1}$ 
                    \State $w_{j+1}=\hat{w}_{j+1}/\beta_{j+1}$
                    \State $\hat{z}_{j+1}=A^Tw_{j+1}-\beta_{j+1}z_j$
                    \State $\alpha_{j+1}=\|\hat{z}_{j+1}\|_2, \quad B(j+1,j+1) = \alpha_{j+1}  $
                    \State $z_{j+1}=\hat{z}_{j+1}/\alpha_{j+1}$
                    % \State $$
                    % \State $$
                    % \State $$
            \EndFor
                % \State $y = y + (1/\theta_d)*prod$
        \State Compute the SVD of $B_{m,m}$ with the smallest $k$ singular values in S, and the corresponding left and right singular vectors in $E$ and $F$
        \State $U = W_m E, \ \ W = U,  \quad w_{k+1} = w_{m+1} $
        \State $V = Z_m F, \ \ Z = V, \quad \hat{z}_{k+1} = A^T w_{k+1} $
        \For{$i=1,\ldots, k$}
            \State $B(i,i) = S(i,i), \quad dp = z_i^T z_{k+1}  $
            \State $\hat{z}_{k+1} = \hat{z}_{k+1} - dp*z_i, \quad B(k+1,i) = dp $
        \EndFor
        \State $\alpha_{k+1} = \|\hat{z}_{k+1}\|, \quad B(k+1,k+1) = \alpha_{k+1}  $
        \State $z_{k+1} = \dfrac{\hat{z}_{k+1}}{\alpha_{k+1}} $
        
    \end{algorithmic}
    \label{Alg:GKrest}
\end{algorithm}

\begin{comment}

\subsection{Least squares and LSQR}
Golub--Kahan bidiagonalization also provides the foundation for iterative methods for least--squares problems. Consider $$\min_{x\in \mathbb{R}^n}\|b-Ax\|_2$$ LSQR seeks an approximate solution in the Krylov subspace     $x_k=Z_k y_k.$ Using the GKB relation, 
    $$b-Ax_k = W_{k+1}\left(\beta_1e_1-B_{k+1,k}y_k\right).$$

Since $W_{k+1}$ is orthonormal,
   $$ \|b-Ax_k\|_2
    =
    \left\|\beta_1e_1-B_{k+1,k}y_k\right\|_2.$$

Thus the large least-squares problem is reduced to
    $$\min_{y\in\mathbb{R}^k}
    \left\|\beta_1e_1-B_{k+1,k}y\right\|_2,
    \qquad
    x_k=Z_k y_k.$$

Thus, the Golub--Kahan process serves two closely related purposes: it provides a projection framework for approximating singular triplets and, through LSQR, an efficient framework for solving large sparse least-squares problems.  In the present work, however, our interest is in the singular value problem.
    
\end{comment}

\subsection{Polynomial preconditioning}

Polynomial preconditioning has been extensively studied; see for example~\cite{La52B,Sti58,Rutis,Sa84b,Sa87b,As87,SmSa,Sa03,seed,PPG,LiXiVeYaSa,PPArn,PPGStable,YeXiSa,PPInd}.
Polynomial preconditioning has the goal of mapping the original spectrum to a better one for Krylov methods.  It reduces orthogonalization, since iterations are reduced.

We will use the polynomial preconditioner in~\cite{PPArn,PPGStable}.  This polynomial is developed by the GMRES~\cite{SaSc} algorithm for solving linear equations.  Let the GMRES residual polynomial be $\pi$ and let $\phi(\alpha) = 1 - \pi(\alpha)$.  Then let the polynomial $p$ be defined by $\phi(\alpha) = \alpha p(\alpha)$.  This $p$ polynomial will be used in our polynomial preconditioned Golub-Kahan iteration.  Algorithm~\ref{Alg:PAtimesv} from~\cite{PPGStable} gives how to multiply $p(A)$ times a vector.

\begin{algorithm}[h!]
    \caption{$ y = p(A) * v$}
    \Input  sparse matrix $A\in \R^{n\times n}$, $v \in \R^{n\times 1}$,  $d$ harmonic Ritz values $\theta_i$.  
    \hspace*{\algorithmicindent}
    \begin{algorithmic}[1]
        \State $prod = v$, $y = zeros(n,1)$, $i=1$ 
            \While{$i<=d-1$}
                    \State $y = y +(1/\theta_i)* prod$
                    \State $prod = prod - (1/\theta_i)*A*prod$
                    \State $i=i+1$
            \EndWhile
                \State $y = y + (1/\theta_d)*prod$
    \end{algorithmic}
    \label{Alg:PAtimesv}
\end{algorithm}

The $p$ polynomial is implemented using the roots of the GMRES residual polynomial $\pi$, which are harmonic Ritz values~\cite{IE,Fr92,PaPavdV,MaSt,IEN,GMRES-IR}.  
This implementation allows for the insertion of extra copies of roots for stability control.  See~\cite[Algorithm 2]{PPGStable} (also~\cite[p.~A21]{PPArn}) for the stability control algorithm.  Examples 3 and 4 in Section 4 below have extra roots added for stability.

\section{Polynomial Preconditioned Golub-Kahan Iteration}
Although Golub -- Kahan bidiagonalization\cite{GK65,GoVa96,BaDeDoRuVa00} avoids explicitly forming $A^TA$, its right search space is still the Krylov space $\mathcal{K}_k(A^TA,A^Tb)$. 
% (see corollary (\ref{cor:ppkrylovspace}) for proof). 
Thus, the convergence difficulties associated with tightly clustered or very small singular values are not eliminated: the spectral information driving the iteration is still associated with the squared singular values \cite{BaDeDoRuVa00,KoBeGa04,JiNi10}. This can lead to very slow convergence when one is interested in finding the small singular values.  Restarting may be required to limit the number of vectors stored.  Then reorthogonalization is needed. 
%Slow convergence, in turn, may require long runs. Moreover, in finite precision the vectors can lose orthogonality, so reorthogonalization may be needed.  When singular vectors are required, the whole subspace needs to be stored. Hence long bidiagonalization runs leads to growing storage costs.  Thus, the Golub-Kahan iteration may need to be restarted to limit storage and orthogonalization costs.

These observations provide the motivation for the polynomial preconditioned Golub--Kahan procedure developed in this section.
% , where we modify the operator generating this Krylov space while retaining the bidiagonal projection structure of the standard method.
Our approach seeks to accelerate convergence by modifying the operator that generates the Krylov subspace.  With less iterations, restarting may not be necesary.

\subsection{Adapting Golub-Kahan for polynomial preconditioning}

%Start with mentioning other preconditioning for G-K

%The goal of applying polynomial preconditioning to singular value computation can be accomplished through the Lanczos algorithm to the $A^T A$.  
%The approach is straightforward to precondition if one has an approximate inverse for $A^T A$.  However, it is not as easy to precondition the Golub-Kahan iteration.  This is based on applying separately $A$ and $A^T$.  If a preconditioner can be found in factored form such as $M = L L^T$, then one can have for the iteration, the matrices $A L^{-T}$ and its transpose, so this adapts easily for the iteration.  

%For polynomial preconditioning, we generally have  $p(A^TA)$ approximately equal to the inverse of $A^TA$, and this preconditioner cannot be easily separated into two pieces that are transposes of each other.  The Golub-Kahan iteration needs to be adapted for this situation.  For this, we orthogonalize one set of vectors with respect to the $p(A^TA)$ norm. Algorithm~\ref{alg:PPGK} has this approach. The $w_j$ vectors are orthogonalized in the standard 2-norm, while the $z_j$ vectors are orthogonalized in the $p(A^TA)$ norm.  Note the $w_j$ vectors correspond to the left singular vectors (called $u$ vectors) and the $z_j$'s are used to form right singular vectors. 
%Kingsley
%Our reason for this approach is not far fetched. We make some connections below.

To precondition the computation of singular values, we find a polynomial $p$ so that $p(A^TA)$ is an approximation to $(A^TA)^{-1}$.  With that, one possible approach is to apply Lanczos iteration to $(A^TA)p(A^TA)$.  However, Lanczos can loose accuracy~\cite{PaSaLSQR}, so it is often better to work with Golub-Kahan.  

Polynomial preconditioning Golub-Kahan is not straightforward, because regular GK relies on being able to separately apply a matrix and its transpose.  If we had a polynomial $q$, with $q(A A^T) \approx (A A^T)^{-\frac{1}{2}}$, then GK could be implemented with $q(A A^T)A$ and its transpose.  Finding such a $q$ is challenging~\cite{FrRHScTs}.  We instead incorporate the $p$ mentioned in the previous paragraph, even though one does not then have a matrix and its transpose.  This is done with an adjustment of the GK iteration.  The left vectors ($w_i$'s) are still orthonormalized with respect to the standard inner-product, but the right vectors ($z_i$'s) use the $p(A^TA)$ inner-product and norm.  

Define $$P\coloneqq p(A^TA), \qquad \langle \, x,y\rangle_P=x^T P y, \ \ \ {\rm and} \ \ \ \|x\|_P=\sqrt{x^TPx}.$$
 For now, we assume that $p(A^TA)$ is positive definite so that this defines a norm. We return to this assumption in Subsection \ref{subsec:pdefinesnorm}. 
 Consider $$\mathcal{V}=\left(\R^n,\langle \, \cdot,\cdot\rangle_P\right),\quad  \mathcal{U}=\left(\R^{\ell},\langle \, \cdot,\cdot\rangle_2\right).$$ Define the forward operator $$F\coloneqq Ap(A^TA): \mathcal{V}\to \mathcal{U}.$$  We make the following proposition to show why we can have a Golub-Kahan iteration with these inner-products. 
 \begin{proposition}
 %\label{prop:mixed-adjoint}
     With respect to the inner products defined above, the adjoint of $F=Ap(A^TA)$ is $F^*=A^T.$
 \end{proposition}

 \begin{proof}
    For $z\in \mathcal{V}, w\in \mathcal{U}$,
 \begin{align*}
     \langle \, Fz,w\rangle_2&=\langle \, Ap(A^TA)z,w\rangle_2\\
     &=z^Tp(A^TA)A^Tw\\
     &=\langle \, z,A^Tw\rangle_P
 \end{align*} Hence $F^*=A^T.$  
 \end{proof} 
%In the standard Golub -- Kahan procedure, we use $A$ and $A^T$ and orthogonalize both sets of vectors in the Euclidean norm. It is not too difficult to see that $A^T$ is the adjoint of $A$ in this Euclidean normalization. As mentioned earlier, the right search space becomes the Krylov space $\mathcal{K}_k(A^TA,A^Tb)$. We get a similar relationship in our mixed inner product construction. We will show in corollary \ref{cor:ppkrylovspace} that the right search space for PP--GK becomes $\mathcal{K_m}\left(A^TAp(A^TA), A^Tb\right)$. 
 %This is the main reason that a Golub--Kahan type recurrence is still possible. In standard Golub -- Kahan procedure we use $A$ and $A^T$ and orthogonalize both sets of vectors in the Euclidean norm. Here we use $Ap(A^TA)$ and $A^T$, but orthogonalize the right vectors in the $p(A^TA)$ norm.

Next, the algorithm for polynomial preconditioned Golub-Kahan (PP-GK) iteration is given.  A shortcut residual norm to help with stopping is given later in Proposition~\ref{prop:shortcutrn}.  
See~\cite{SiZh,BaGK13} for reorthogonalization of Golub-Kahan iteration and that only one set of vectors needs to be reorthogonalized.  In the algorithm, there is an option of reorthogonalizing the $w_i$ vectors (the left vectors).  
The algorithm is followed by more justification.  
 
\begin{algorithm}[h!]
\caption{Polynomial Preconditioned Golub-Kahan (PP-GK) Algorithm}
\label{alg:PPGK}
\begin{algorithmic}[1]
%\Require $A\in\mathbb{R}^{n\times m}$ and starting vector $b\in\mathbb{R}^{n}$ (generally a random vector).
\State Choose the polynomial degree $d$ and starting vector $b\in\mathbb{R}^{\ell}$ (generally a random vector) where $A$ is $\ell \times n$.
\State Construct a polynomial preconditioner $p$ by applying GMRES to $A^TA x = A^T b$ for $d$ iterations.  Compute the harmonic Ritz values (eigenvalues of $H_{\deg,\deg}^{} + h_{\deg+1,\deg}^2 @@f e_\deg^T$, where $f = H_{\deg,\deg}^{-*} e_\deg^{}$ with $H_{d,d}$ the upper-Hessenberg matrix formed by GMRES and $e_\deg=[0,\ldots,0,1]^T$~\cite{PPGStable}).  These are roots of the GMRES residual polynomial $\pi$ and are the $\theta_i$'s used by Algorithm \ref{Alg:PAtimesv} to implement $p$.  Apply~\cite[Algorithm 2]{PPGStable} to add extra copies of these roots for stability.
\State $\beta_1=\|b\|_2, \quad w_1=\dfrac{b}{\beta_1}$
\State $\hat{z}_1 = A^T w_1, \quad \widehat{pz}_1 = p(A^TA) \hat{z}_1$
\State $\alpha_1 = \sqrt{\hat{z}_1^T \widehat{pz}_1}, \quad z_1=\dfrac{\hat{z}_1}{\alpha_1}, \quad pz_1=\dfrac{\widehat{pz}_1}{\alpha_1}, \ \ B(1,1) = \alpha_1 $
\For{$j=1, 2, \ldots m $}
\State $\hat{w}_{j+1} = A \thinspace (pz_j) -\alpha_j w_j $
\For{$i=1:j$} (optional reorthogonalization)
\State $\mu = w_i^T \hat{w}_{j+1}, \quad  \alpha_j = \alpha_j + \mu  $
\State $ \hat{w}_{j+1} = \hat{w}_{j+1} - \mu w_i $
\EndFor\State $\beta_{j+1} = \|\hat{w}_{j+1}\|$, \quad $w_{j+1}=\dfrac{\hat{w}_{j+1}}{\beta_{j+1}}, \quad B(j+1,j) = \beta_{j+1} $
\State $\hat{z}_{j+1}=A^T w_{j+1}-\beta_{j+1} z_j$,  \quad $\widehat{pz}_{j+1} = p(A^TA) \hat{z}_{j+1}$
\State $\alpha_{j+1} = \sqrt{\hat{z}_{j+1}^T\widehat{pz}_{j+1}}, \quad B(j+1,j+1) = \alpha_{j+1}  $ 
\State $z_{j+1}=\dfrac{\hat{z}_{j+1}}{\alpha_{j+1}}, \quad pz_{j+1}=\dfrac{\widehat{pz}_{j+1}}{\alpha_{j+1}}   $
\EndFor
\State SVD of the bidiagonal: $B_{m+1,m} = Q \tilde{\Sigma} Y^T$.  So $B_{m+1,m} y_i=\tilde{\sigma}_i q_i, \
    B_{m+1,m}^T q_i=\tilde{\sigma}_i y_i$
\State Singular vectors \& values of $A$: $u_i=W_{m+1}q_i, \ \tilde{v}_i=Z_m y_i, \ v_i= \frac{\tilde{v}_i}{\|\tilde{v}_i\|}$, \ $\sigma_i = u_i^TA v_i$ 
    
\end{algorithmic}
\end{algorithm}

For Line 18 of the algorithm,
$$
    W_{m+1}=[w_1,\ldots,w_{m+1}], \qquad Z_m=[z_1,\ldots,z_m].
$$
In exact arithmetic,
$$
    W_{m+1}^T W_{m+1}=I, \qquad Z_m^Tp(A^TA)Z_m=I.
$$
The proof is now given.
\begin{theorem}
    From Algorithm~\ref{alg:PPGK}, $\mathcal{S}=\{w_1,\dots,w_j\}$ is an orthonormal set in the Euclidean norm and $\mathcal{T}=\{z_1,\dots,z_j\}$ is orthonormal in the $p(A^TA)$ norm.  Let $\hat{w}_{j+1}=Ap(A^TA)z_j-\alpha_jw_j$ and $\hat{z}_{j+1}=A^Tw_{j+1}-\beta_{j+1}z_j$. Then $\hat{w}_{j+1}\perp_2 \mathcal{S}$ and $\hat{z}_{j+1}\perp_P\mathcal{T}$.
\end{theorem}
\begin{proof}
    We first show that $\hat{w}_{j+1}\perp_2 \mathcal{S}$, and then use the fact that $\{w_1,\dots,w_{j+1}\}$ is an orthonormal set to prove that $\hat{z}_j\perp_P\mathcal{T}$. Let $w_i\in\mathcal{S}$, then
    \begin{align} \nonumber
        w_i^T\hat{w}_{j+1}&=w_i^TAp(A^TA)z_j-\alpha_jw_i^Tw_j \\ \nonumber
        &=(A^Tw_i)^Tp(A^TA)z_j-\alpha_jw_i^Tw_j \\ \nonumber
        &=(\hat{z}_i+\beta_jz_{i-1})^Tp(A^TA)z_j-\alpha_j w_i^Tw_j \\
        &=\hat{z}_i^Tp(A^TA)z_j+\beta_jz_{i-1}^Tp(A^TA)z_j-\alpha_j w_i^Tw_j. \label{eq:1}
    \end{align}
    If $i<j$, then (\ref{eq:1}) is zero due to the orthogonality of the $z_k$'s and $w_k$'s. If $i=j$, then (\ref{eq:1}) becomes
    \begin{align} \nonumber
        \hat{z}_{j}^Tp(A^TA)z_j+\beta_jz_{j-1}^Tp(A^TA)z_j-\alpha_j w_j^Tw_j=\alpha_j-\alpha_j=0
    \end{align}
    Hence, $\hat{w}_{j+1}\perp_2\mathcal{S}$, and $w_{j+1}=\frac{\hat{w}_{j+1}}{\|\hat{w}_{j+1}\|_2}\perp_2\mathcal{S}$.

    Now we show the orthogonality of $\hat{z}_{j+1}$. Let $z_i\in \mathcal{T}$, then 
    \begin{align}\nonumber
        z_i^Tp(A^TA)\hat{z}_{j+1}&=z_i^Tp(A^TA)A^Tw_{j+1}-\beta_{j+1}z_i^Tp(A^TA)z_j\\ \nonumber
        &= (Ap(A^TA)z_i)^Tw_{j+1}-\beta_{j+1}z_i^Tp(A^TA)z_j \\ \nonumber
        &= (\hat{w}_{i+1}+\alpha_iw_i)^Tw_{j+1}-\beta_{j+1}z_i^Tp(A^TA)z_j \\
        &= \hat{w}_{i+1}^Tw_{j+1}-\beta_{j+1}z_i^Tp(A^TA)z_j. \label{eq:2}
    \end{align}
    If $i<j$, then (\ref{eq:2}) is zero due to the orthogonality of the $z_k$'s and $w_k$'s. If $i=j$, then (\ref{eq:2}) becomes
    $$\hat{w}_{j+1}^Tw_{j+1}-\beta_{j+1}z_j^Tp(A^TA)z_j=\beta_j-\beta_j=0.$$
    Therefore, $\hat{z}_{j+1}\perp_P\mathcal{T}$.
\end{proof}

Now, from the quantities computed over the $m$ steps of the PP--GK algorithm, the following significant relations can be established:
% after $k$ steps, the PP-GK algorithm gives the following relations: 
\begin{equation}\label{eq: PPGK}
\begin{aligned}
    Ap(A^TA) Z_m &= W_{m+1} B_{m+1,m}\\
    A^TW_{m+1}&=Z_kB_{m+1,m}^T+\alpha_{m+1}z_{m+1}e^T_{m+1}
\end{aligned}
\end{equation}
where $B_{m+1,m}$ is as defined previously. 
%These relations have the same form as those of standard Golub -- Kahan procedure. The difference is that the columns of $W_{m+1}$ are orthonormal in the Euclidean inner product, whereas the columns of $Z_m$ are orthonormal in the $p(A^TA)$-inner product.

% \subsection{Krylov space associated with PP--GK}
\begin{corollary}\label{cor:ppkrylovspace}
    The right basis generated by Algorithm \ref{alg:PPGK} satisfies $$\text{span}(z_1,\ldots z_m)=\mathcal{K}_m\left(A^TAp(A^TA), A^Tb\right)$$ and 
    \begin{equation}\label{eq:pp-lanczos} A^TAp(A^TA)Z_m=Z_mB_{m+1,m}^TB_{m+1,m}+\alpha_{m+1}\beta_{m+1}z_{m+1}e^T_{m}
\end{equation}
Thus Algorithm \ref{alg:PPGK} is a Lanczos process for $A^TAp(A^TA)$ in the $p(A^TA)$ -- inner product.
\end{corollary}

\begin{proof}
  Applying $A^T$ to the first relation in \ref{eq: PPGK} and using the second relation gives \begin{align*}
      A^TAp(A^TA)Z_m&=A^TW_{m+1} B_{m+1,m}\\
      &=Z_mB_{m+1,m}^TB_{m+1,m}+\alpha_{m+1}z_{m+1}e^T_{m+1}B_{m+1,m}
  \end{align*}
  Since $B_{m+1,m}$ is lower bidiagonal, $$ e_{m+1}^TB_{m+1,m} = \beta_{m+1}e_m^T,$$
which gives (\ref{eq:pp-lanczos}). Then $\text{span}(z_1,\ldots z_m)=\mathcal{K_m}\left(A^TAp(A^TA), A^Tb\right)$ follows from the corresponding Lanczos process. 
\end{proof}

\subsection{Computing singular values and vectors and a shortcut residual norm}
% The bidiagonal matrix in \eqref{eq: PPGK} corresponds to the operator $Ap(A^TA)$ under the mixed inner products.  Its singular values therefore should not be interpreted directly as approximations to the singular values of $A$. Nevertheless, the relevant singular vector directions are the same. This observation is formalized in the following proposition.

The bidiagonal matrix in \eqref{eq: PPGK} arises from applying $Ap(A^TA)$ to the right basis vectors, and $A^T$ to the left basis vectors. Consequently, the singular values of the bidiagonal matrix are not directly approximations to the singular values of $A$. Instead, the PP--GK process naturally leads to the preconditioned system 
\begin{align} \label{eq:SVDPP1}
    Ap(A^TA)\tilde{v}=\tilde{\sigma} \tilde{u}\\ \label{eq:SVDPP2}
    A^T\tilde{u}=\tilde{\sigma} \tilde{v}.
\end{align}
The following theorem establishes the relationship between a solution
of this system and a singular triplet of $A$.
\begin{theorem}
\label{thm:PPGKrelation}
Suppose $p(A^TA)$ is symmetric positive definite, and $\phi(\alpha)=\alpha p(\alpha).$
Assume that $\phi$ is injective on the spectrum of $A^TA$. Let
$\tilde{\sigma}\geq 0$, $\tilde{u}$, and $\tilde{v}$ satisfy (\ref{eq:SVDPP1}) and (\ref{eq:SVDPP2}), with $$\|\tilde{u}\|_2=1, \qquad \|\tilde{v}\|_P=1.$$
Then
$$\left(\tilde{\sigma}\|\tilde{v}\|_2,\, \tilde{u},\, \frac{\tilde{v}}{\|\tilde{v}\|_2} \right)$$
is a singular triplet of $A$.
\end{theorem}
\begin{proof}
     Applying $A^T$ to (\ref{eq:SVDPP1}) and using (\ref{eq:SVDPP2}) gives
    \begin{align*}
        A^TAp(A^TA)\tilde{v}&=\tilde{\sigma} A^T\tilde{u}\\
         \phi(A^TA)\tilde{v}&=\tilde{\sigma}^2\tilde{v}.
    \end{align*}
So $\tilde{v}$ is an eigenvector of $\phi(A^TA)$. Notice that since $A^TA$ is symmetric, we can let $$A^TA=Q\Lambda Q^T.$$ Then $$\phi(A^TA)=Q\phi(\Lambda)Q^T.$$ Because $\phi$ is injective on $\Lambda(A^TA)$, distinct eigenvalues of $A^TA$ remain distinct under $\phi$. Therefore, an eigenvector of $\phi(A^TA)$ belongs to a single eigenspace of $A^TA.$ Thus for some singular value $\sigma$ of $A$, 
% then $v$ is an eigenvector of $A^TA$, say
$$A^TAv=\sigma^2v.$$
% for some singular value $\mu$ of $A$.
It follows that
    $$p(A^TA)v=p(\sigma^2)v.$$
Now use the normalization $\|\tilde{v}\|_P=1$ to get 
$$1=\tilde{v}^Tp(A^TA)\tilde{v}=p(\sigma^2)\tilde{v}^T\tilde{v}=p(\sigma^2)\|\tilde{v}\|_2^2.$$
Divide by $\|\tilde{v}\|_2^2$ to get 
\begin{equation} \label{polyNormRel}
   \dfrac{1}{\|\tilde{v}\|_2^2}=p(\sigma^2). 
\end{equation}
Combining equation (\ref{polyNormRel}) and the fact that $Ap(A^TA)\tilde{v}=Ap(\sigma^2)\tilde{v}$, then equation (\ref{eq:SVDPP1}) becomes
\begin{align*}
    A\left(\frac{1}{\|\tilde{v}\|_2^2}\right)\tilde{v}=\tilde{\sigma} \tilde{u}.
\end{align*}
Multiplying by $\|\tilde{v}\|_2$ on both sides to get 
\begin{equation} \label{eq:newPPGK1}
    A\left(\frac{\tilde{v}}{\|\tilde{v}\|_2}\right)=(\tilde{\sigma}\|\tilde{v}\|_2)\tilde{u}. 
\end{equation}
We can rewrite (\ref{eq:SVDPP2}) as
\begin{equation} \label{eq:newPPGK2}
    A^T\tilde{u}=(\tilde{\sigma}\|\tilde{v}\|_2)\left(\dfrac{\tilde{v}}{\|\tilde{v}\|_2}\right). 
\end{equation}
Since both $\tilde{u}$ and $\frac{\tilde{v}}{\|\tilde{v}\|_2}$ are norm 1 in the Euclidean norm, equations (\ref{eq:newPPGK1}) and (\ref{eq:newPPGK2}) show that 
$$\left(\tilde{\sigma}\|\tilde{v}\|_2,\tilde{u},\frac{\tilde{v}}{\|\tilde{v}\|_2}\right)$$ is a singular triplet of $A$.
\end{proof}

%We now take a close look at the quantities obtained from PP--GK. 
% \begin{proposition}
%    % Let $A=U\Sigma V^T$ be the singular value decomposition of $A$. Then the singular value decomposition of $Ap(A^TA)$ is given by \[ Ap(A^TA)=U\Sigma p(\Lambda^2)V^T. \] Hence, 
%    The singular vectors of $Ap(A^TA)$ coincide with those of $A$.
% \end{proposition}
% \begin{proof}
%   Let $A=U\Sigma V^T$  be the singular value decomposition of $A$. We know that $A^T=V\Sigma U^T$. Then \begin{align*}
%        A^TA&=V\Sigma^T\Sigma V^T\\
%     p(A^TA)&=Vp\left(\Sigma^T\Sigma\right)V^T\\
%        \Rightarrow \quad Ap(A^TA)&=U\Sigma p\left(\Sigma^T\Sigma\right)V^T
%    \end{align*} 
% \end{proof} 
%After $m$ steps of PP--GK, we compute the SVD of $B_{m+1,m}$: $$B_{m+1,m} y_i=\tilde{\sigma}_i q_i, \qquad
 %   B_{m+1,m}^T q_i=\tilde{\sigma}_i y_i,$$ 
  %  where $\|q_i\|_2=\|y_i\|=1.$ 
    % Here $q_j,\, y_j$ are approximate left and right singular vectors of $B_{k+1,k}$ with corresponding singular value $\widehat{\sigma}_j$. 

%Define $$\tilde{u}_i=W_{m+1}q_i, \qquad \tilde{v}_i=Z_jy_i.$$ 
%Since the columns of $W_{m+1}$ are orthonormal in the Euclidean inner
%product and the columns of $Z_m$ are orthonormal in the $p(A^TA)$-inner product, $$ \|\tilde{u}_i\|_2=1, \qquad \|\tilde{v}_i\|_P=1.$$
Using the PP--GK relations in Equation~(\ref{eq: PPGK}), it is easy to see that \begin{align*}
    Ap(A^TA)\tilde{v}_i &= Ap(A^TA) Z_m y_i\\
    &=W_{m+1}B_{m+1,m}y_i\\
    &=\tilde{\sigma}_i W_{ +1}q_i\\
    &=\tilde{\sigma}_i\tilde{u}_i
\end{align*}
Thus the first equation of the preconditioned system \eqref{eq:SVDPP1} is satisfied exactly by the projected quantities. For the second equation,
\begin{align*}
    A^T\tilde{u}_i&=A^TW_{m+1}q_i\\
&=Z_m B_{m+1,m}^Tq_i+\alpha_{m+1}z_{m+1}e^T_{m+1}q_i\\
&=\tilde{\sigma}_i Z_m y_i+\alpha_{m+1}\left(e^T_{m+1}q_i\right)z_{m+1}\\
&=\tilde{\sigma}_i\tilde{v}_i+\alpha_{m+1}\left(e^T_{m+1}q_i\right)z_{m+1} 
\end{align*}

Thus \begin{equation}\label{eqn: stoptest1}
    A^T\tilde{u}_i - \tilde{\sigma}_i\tilde{v}_i = \alpha_{m+1}\left(e^T_{m+1}q_i\right)z_{m+1} 
\end{equation}
So, when $$\alpha_{m+1}\left|e^T_{m+1}q_i\right|\|z_{m+1}\|_2$$ is small, the pair $\left(\tilde{u}_i, \tilde{v}_i\right)$ approximately satisfies the system \eqref{eq:SVDPP1}--\eqref{eq:SVDPP2}.

Motivated by Theorem~\ref{thm:PPGKrelation}, the Euclidean
normalized approximate singular vectors are 
\begin{equation}\label{eqn: svects}
v_i=\frac{\tilde{v}_i}{\|\tilde{v}_i\|_2}, \qquad u_i=\tilde{u}_i.
\end{equation}
The corresponding singular value of $A$ may then be approximated
directly from the projected singular value by
\begin{equation}\label{eq:PPGK-sigma-recovery}
    \sigma_i = \tilde{\sigma}_i\|\tilde{v}_i\|_2.
\end{equation}
For an exact solution of the preconditioned system, Theorem~\ref{thm:PPGKrelation}
shows that this is exactly the corresponding singular value of $A$.
One can also compute the singular value using $$\sigma_i = u_i^TA v_i,$$ which is in Algorithm~\ref{alg:PPGK} and is used in the testing in the next section.

From (\ref{eqn: stoptest1}), (\ref{eqn: svects}) and (\ref{eq:PPGK-sigma-recovery}), we get the following shortcut residual norm formula that can assist in stopping PP-GK. 
 \begin{proposition} Shortcut $A^T$-residual norm for PP-GK.\label{prop:shortcutrn}
$$\|A^T u_i - \sigma_j v_i\|_2 = \alpha_{m+1}\left|e^T_{m+1}q_i\right|\|z_{m+1}\|_2.$$
 \end{proposition}

\subsection{Conditions for $p(A^TA)$ to Define a Norm}\label{subsec:pdefinesnorm} 
% \subsection{\texorpdfstring{Conditions for $p(A^TA)$ to Define a Norm} {Conditions for p(A^TA) to Define a Norm}}\label{subsec:pdefinesnorm}
The preceding construction assumes that $$\|x\|_P^2=x^Tp(A^TA)x$$ defines a norm. 
%Since $A^TA$ is symmetric positive semidefinite, this question can be characterized directly from the polynomial.   
For this we need $p(A^TA)$ to be symmetric positive definite.  This happens if $p(\lambda_i)>0$ for every eigenvalue $\lambda_i$ of $A^TA$.

\begin{comment}

\begin{claim}\label{pdiff}
    $p(A^TA)$ is positive definite if $p(\lambda_i)>0$ for every eigenvalue $\lambda_i$ of $A^TA$.
\end{claim}

\begin{proof}
    Let  $A=U\Sigma V^T$ be the singular value decomposition of $A$, with then $A^TA=V\Lambda V^T, \, \Lambda=\Sigma^T\Sigma$ so that $p(A^TA)=Vp(\Lambda)V^T.$

   Let $\lambda_1,\ldots, \lambda_n$ denote the eigenvalues of $A^TA$, with each $\lambda_i\geq 0$ since $A^TA$ is symmetric positive semidefinite. Observe that $\Lambda =\text{diag}(\lambda_1, \ldots, \lambda_n)$. Consequently, $$p(A^TA)>0 \quad\Longleftrightarrow\quad p(\lambda_i)>0 \quad\text{for every }\lambda_i\in\text{spectrum}(A^TA).$$
\end{proof}
\end{comment}

\begin{remark}
    By construction, $$\pi(\alpha)=1-\alpha p(\alpha).$$ This means that for $\lambda_i>0,$ we can write $$p(\lambda_i)=\dfrac{1-\pi(\lambda_i)}{\lambda_i}.$$ It follows that $$p(\lambda_i)>0 \quad \iff \quad \pi(\lambda_i)<1.$$
\end{remark}

The paper \cite{PPInd} gives an algorithm for checking if $\pi(\alpha)<1$ between desired interval(s) using splines, but using bisection and the polynomial derivative could be more reliable.  Graphing the polynomial is also possible.  

The GMRES $\pi$ polynomial is not guaranteed to be below 1 over the spectrum of $A^TA$.  However, since it is the residual polynomial, it is striving to be near zero over the spectrum.  Thus it will be below one except for an unusual situation such as a skewed starting vector for the GMRES iteration.  A random starting vector is recommended for the GMRES iteration that generates the polynomial.

Having $\pi$ below one is equivalent to $\phi$ staying above zero.  See Figure~\ref{fig:WellC} for $\phi$ polynomials, and note that after the origin, they move toward 1 and away from 0. 

We have experimented with $p$ polynomials that are purposely adjusted to not give positive definite.  Sometimes the algorithm is still effective, but there may be bad results especially if $\phi$ dips well below zero.

\section{Computing Small Singular Values and Vectors}

%THINK about THIS:
%It would also be interesting to monitor $A^* p(A A^*)r = p(A^*A)A^*r$, or something like it, not sure exactly, instead of $A^*r$.  Why? Because if $p(A A^*)$ is a reasonable approximation of $A^{-1}$, then $p(A A^*)r \approx x-\hat x$, so it approximates the error.  Second reason would be if it is more readily available in PP G-K. 
%Is it?   Probably don't have it quite right?

%\subsection{Experiments} 

Four examples are given of the performance of polynomial preconditioned Golub-Kahan iteration.  These experiments will show that PP-GK can be much faster at computing small singular values and vectors than standard restarted Golub-Kahan.  The polynomial preconditioning moves most of the spectrum of $A^TA$ near to one.  However, the smallest eigenvalues are mapped relatively near to zero.  The separates them from the others and makes them easier to compute.  

Tests are also done for the polynomial preconditioned Lanczos algorithm with $A^T A$ (PP-Lanczos).  As mentioned earlier, applying polynomial preconditioning to Lanczos is more straight-forward.  However it will be shown that this can be less accurate.  Lanczos' loss of accuracy compared to Golub-Kahan for finding singular values backs up what was observed in~\cite{PaSaLSQR} for solving least squares problems.

\begin{figure}[t!]
\begin{center}
\includegraphics[width=4.25in]{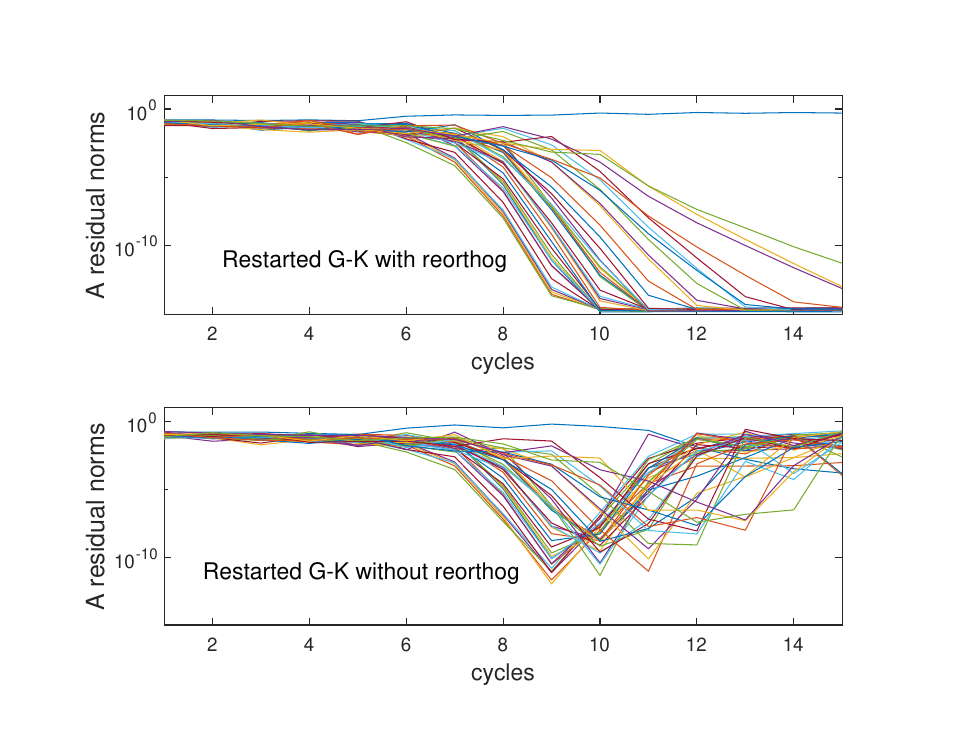}
\end{center}

\vspace*{-20pt}
\caption{\label{fig:WellB} The matrix is Well1850 for Example 1.  Restarted Golub-Kahan (specifically GK(100,40)) computes the smallest 30 singular values.  $A$-residual norms are shown for the 40 smallest singular values.  The top of the figure uses reorthogonalization of one set of vectors and the lower is without reorthogonalization. }
\end{figure}

Here we do not restart PP-GK, because this can slow convergence and limit the number of singular values that are found.  PP-GK without restarting can sometimes find very many small singular values.  Another reason to avoid restarting is that it makes reorthogonalization necessary (Figure~\ref{fig:WellB} has an example of this).  Instead we use polynomials of high enough degree to give a reasonable number of iterations. 

This paragraph discusses residual norms for the different methods.  For the approximate singular triplet $(\sigma,u,v)$ with $u$ and $v$ of norm one, the $A^T$-residual norm is $\|A^T u - \sigma v\|$, while the $A$-residual norm is $\|A v - \sigma u\|$.  Regular restarted Golub-Kahan as implemented in Algorithm~\ref{Alg:GKrest} automatically produces $A^T$-residual norms near zero (even when there are not accurate approximations), so we only look at the $A$-residual norms.  Conversely for PP-Lanczos, the $A$-residual norms are essentially zero, so we only observe the $A^T$-residual norms.   Both $A$ and $A^T$-residual norms are of interest for PP-GK.  However during the iteration, we only have the shortcut formula of Proposition~\ref{prop:shortcutrn} for the $A^T$-residual norm.

{\it Example 1.} We compare methods for computing the small singular values and singular vectors of the matrix Well1850 from the SuiteSparse Matrix Collection.  It is size 1850 by 712.  The smallest 30 singular values are found to residual norms below $10^{-8}$.  Restarted Golub-Kahan is implemented by building out the subspaces to size 100 each cycle, then restarting the next cycle with 40 vectors (so GK(100,40)).  The upper part of Figure~\ref{fig:WellB} has A-residual norms for this method with reorthogonalization of the $z_j$ vectors.  These residual norms are computed at the end of each cycle for the approximations to the smallest 40 singular values.  All 30 smallest singular values are found after 11 cycles.  
The bottom half of the figure shows residual norms for GK(100,40) without reorthogonalization.  While the singular values begin to converge, they soon lose all accuracy.  This demonstrates that reorthogonalization is necessary.  All future tests of restarted Golub-Kahan will have reorthogonalization.

\begin{figure}[t!]
\begin{center}
\includegraphics[width=4.25in]{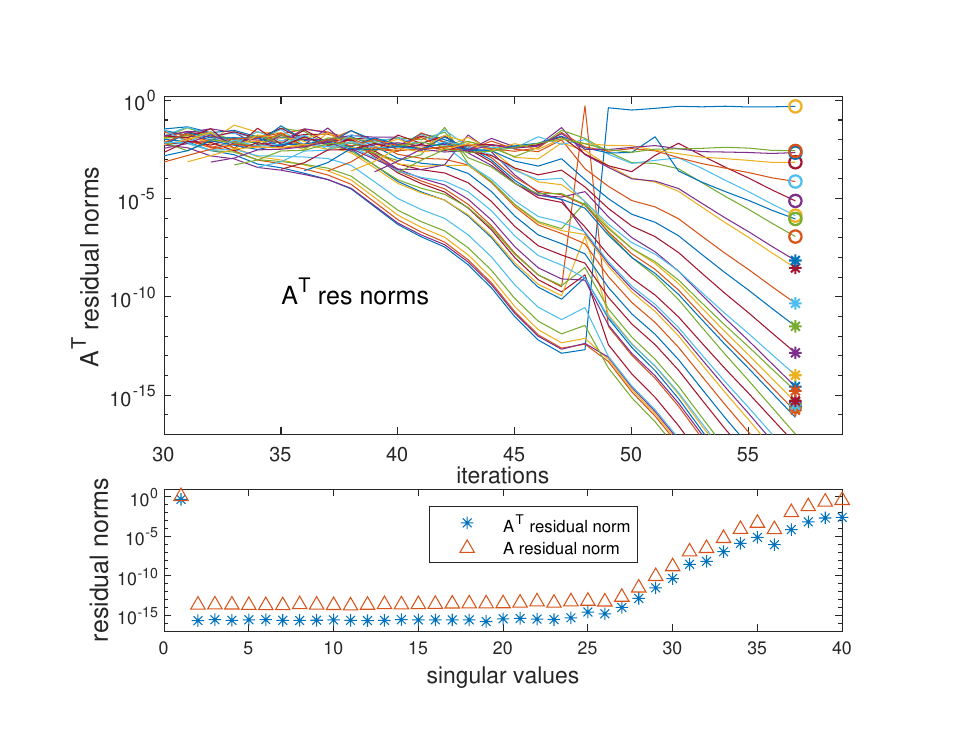}
\end{center}

\vspace*{-20pt}
\caption{\label{fig:WellA} For the matrix Well1850, PP(20)-GK is run with reorthogonalization. The shortcut $A^T$-residual norm curves are shown at every iteration for the smallest 40 approximate singular values.  The bottom part of the figure compares the $A^T$ and $A$-residual norms at the end of the run. }
\end{figure}

Figure~\ref{fig:WellA} has results for PP(20)-GK, so $\phi$ is a degree $d=20$ polynomial.   Shortcut $A^T$-residual norms are checked every iteration, and 40 are shown in the top part of the figure.  At the last iteration, the actual $A^T$-residual norms are given with asterisks for the converged values and circles for non-converged.  These all agree well with the shortcut residual norms except that the shortcut values keep going down below $10^{-15}$. 
The lower part of the figure compares the $A$ and $A^T$-residual norms at the end, and the $A$-residual norms are not quite as low as the $A^T$ ones that have been followed during the iteration.  

Table~\ref{tab:Well} compares methods.  Polynomial preconditioned Golub-Kahan uses many less vector operations (dot products and daxpy's) than restarted and reorthogonalized Golub-Kahan.  This is because iterations are dramatically reduced.  Dot products go down by a factor of 20 for PP(20)-GK with reorthogonalization and nearly two orders of magnitude without.  
Without reorthogonalization, PP-GK gets eight extra rough approximate singular values mixed in with the 30 good approximations. These are on the way to becoming extra copies of the accurate singular values.  The accurate singular values and vectors have residual norms of about the same precision as those found with reorthogonalization. 

\begin{figure}[t!]
\begin{center}
\includegraphics[width=4.25in]{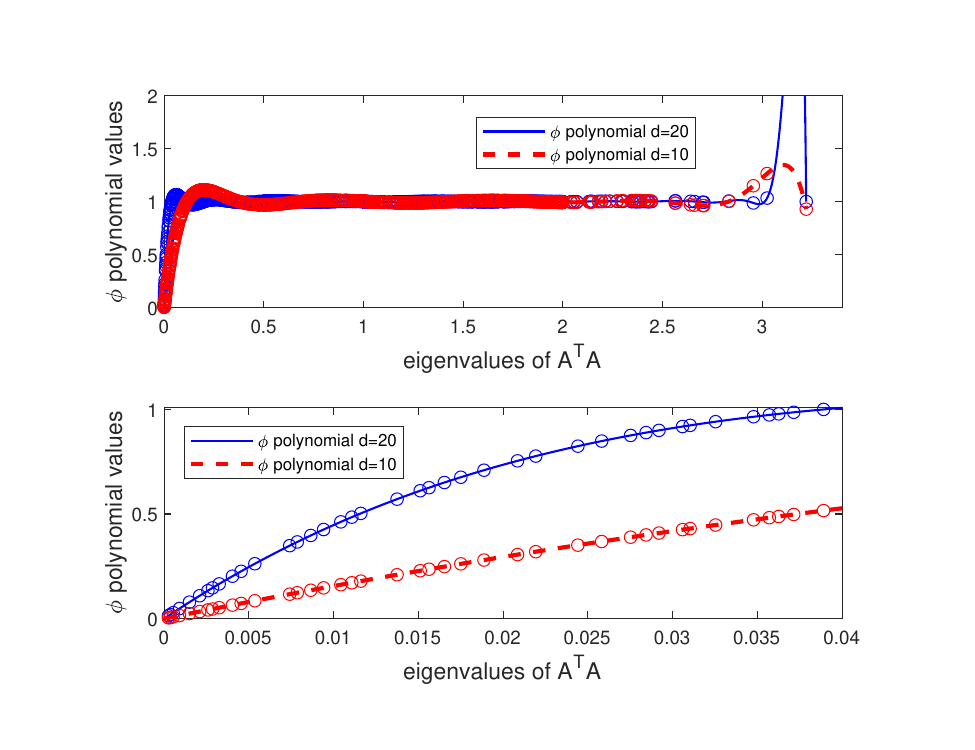}
\end{center}

\vspace*{-20pt}
\caption{\label{fig:WellC} For the matrix Well1850, $\phi$ Polynomials of degree 10 and 20 are shown in the top of the figure.  The bottom has a closeup of the polynomials over the lowest 40 eigenvalues of $A^TA$. }
\end{figure}

The top part of Figure~\ref{fig:WellC} shows the $\phi$ polynomials of degree 10 and 20.  Closeups of these polynomials over the range of the smallest 40 eigenvalues of $A^TA$ are shown in the lower part of the figure.  The circles show the values of the polynomial at these eigenvalues.  The degree 20 polynomial is effective in computing the desired 30 smallest singular values.  However, if many more were needed, this polynomial could not find them, because it maps eigenvalues numbered 36 to 40 very close to 1.0, which mixes them in with the rest of the spectrum..  This possibility of the polynomial not separating out all of the desired spectrum of $A^TA$ from the rest is called an ``Easy problem" in~\cite[Section 6.2]{PPArn}.  The degree 10 polynomial separates the small eigenvalues more from the rest of the spectrum since they are mapped well away from 1.0.  So with degree 10 polynomial preconditioning, it is possible to find more than 40 of the smallest.  

The eigenvalues of $A^TA$, the singular values of $A$ squared, control the convergence of a Krylov method such as Golub-Kahan.  
We now look at a relative gap, the quantity $\frac{\lambda_{41} - \lambda_{30}}{\lambda_{max} - \lambda_{30}} = 0.0044 $.  This gives an indication of how difficult it is for GK to compute the 30th singular value when it is restarted with 40 approximate left and right singular vectors.  After preconditioning with the degree 20 polynomial, the relative gap is improved: 
$\frac{\phi(\lambda_{41}) - \phi(\lambda_{30})}{\phi(\lambda_i)_{max} - \phi(\lambda_{30})} = 0.75. $    See~\cite{Pa,Sa11} for more on symmetric Lanczos convergence.

Golub-Kahan iteration is mathematically equivalent to Lanczos applied to $A^TA$ or $A A^T$.  We next discuss  polynomial preconditioning the Lanczos approach.  The polynomial can be implemented more efficiently for Lanczos, because it can use exclusively the $\phi$ polynomial mentioned in Section 2.3, while the Golub-Kahan implementation has the $p$ polynomial (there are two daxpy's per matrix-vector product for $p$ versus one for $\phi$).  
A disadvantage for PP-Lanczos is that you cannot easily monitor a residual norm as you go along.  
However, the main difference is that the singular values and vectors are not as accurate with PP-Lanczos as for PP-GK.  In this example with Well1850, the smallest singular value from PP-Lanczos has $A^T$-residual norm of $3.4 * 10^{-12}$ compared to PP-GK giving $2.2*10^{-14}$.  Example 2 will show much more difference in accuracy from the two approaches.  
Table~\ref{tab:Well} has a column for reorthogonalized polynomial preconditioned Lanczos and shows that it has the lowest vector operations.  This is because PP-Lanczos only deals with one set of vectors.  
While not shown in the table, PP-Lanczos without reorthogonalization brings down vector operations even more, to 3503.

%%%%%%%%%%%%%%%%%%%%%%%%%%%%%%%%%%%%%%%%%%%%%%%%%%%%%%%%%%%%%%%%%%%%%%%%%%%%%%
%%%%%%%%%%%%%%%%%%%%%%%%%%%%%%%%%%%%%%%%%%%%%%%%%%%%%%%%%%%%%%%%%%%%%%%%%%%%

%%%%%%%%%%%%%%%%%%%%%%%%%%%%%%%%%%%%%%%%%%%%%%%%%%%%%%%%%%%%%%%%%%%%%%%%%%%%%%
%%%%%%%%%%%%%%%%%%%%%%%%%%%%%%%%%%%%%%%%%%%%%%%%%%%%%%%%%%%%%%%%%%%%%%%%%%%%

\begin{table}
\caption{Well1850 matrix. Compare methods without and with polynomial preconditioning.  PP(20)-GK refers to a degree 20 $\phi$ polynomial used to precondition Golub-Kahan iteration.  The number of matrix-vector products is given as ``mvp's".  Dot products are counted between length $n$ vectors (including vector norms).  Vector op's includes both dot products and daxpy's. }
\label{tab:Well}
\begin{center}
\begin{tabular}{|c||c|c|c|c|}  \hline
                &  GK(100,40)       & PP(20)-GK         & PP(20)-GK         & PP(20)-Lan     \\ 
                &  with reorth      & with reorth       & w/o reorth        & with reorth     \\ \hline \hline
cycles or iter's  & 11 cyc's        & 57 it's           & 64 it's           &  57 it's                      \\ \hline
mvp's           & 1851              & 2440              & 2720              &  2362      \\ \hline
dot prod's      & 49,602            & 2399              & 556               &  2272   \\ \hline
vector op's     & 188,164           & 9485              & 6494              &  6608    \\ \hline
time (sec's)    & 0.48              & 0.17              & 0.17              &  0.15       \\ \hline
%PP(100)--Lanczos  &  300    &  Yes       &  \textcolor[rgb]{0.70,0.00,0.00}{28.4}        &   Finds all      \\ \hline
\end{tabular}
\end{center}
\end{table}

%%%%%%%%%%%%%%%%%%%%%%%%%%%%%%%%%%%%%%%%%%%%%%%%%%%%%%%%%%%%%%%%%%%%%%%%%%%%%%
%%%%%%%%%%%%%%%%%%%%%%%%%%%%%%%%%%%%%%%%%%%%%%%%%%%%%%%%%%%%%%%%%%%%%%%%%%%%

\begin{figure}[t!]
\begin{center}
\includegraphics[width=4.25in]{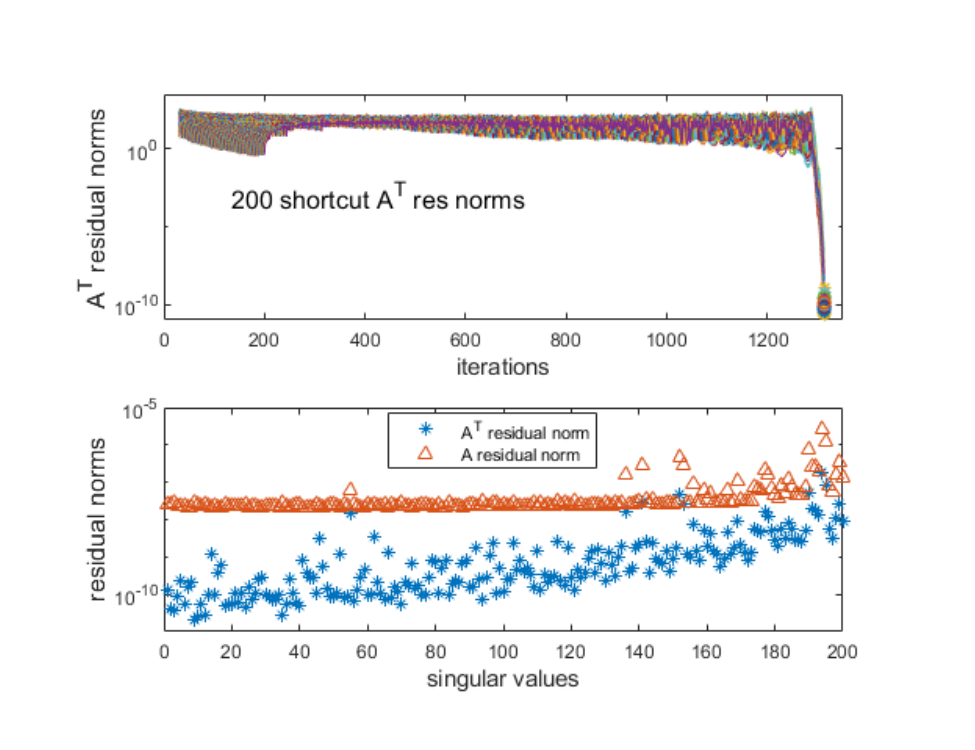}
\end{center}

\vspace*{-20pt}
\caption{\label{fig:Diag} The matrix of Example 2 is diagonal with singular values from 1 to 100{,}000. The upper part of the figure shows 200 shortcut $A^T$-residual norms at every iteration for PP(200)-GK.  The lower part compares $A^T$ to $A$-residual norms at the end of the run.  }
\end{figure}

{\it Example 2.} 
The matrix is square and diagonal of size $n=100{,}000$ with diagonal elements $1, 2, 3, \ldots, 100{,}000$.  Finding the small singular values is difficult because the eigenvalues of $A^TA$ range from 1 to $10^{10}$ with the small ones relatively packed together.  For this reason we use a much higher degree $\phi$ polynomial with $d=200$ for the preconditioning.  
PP(200)-GK has monitoring of 200 shortcut residual norms and is stopped when 30 of them go below $10^{-10}$.  The top of Figure~\ref{fig:Diag} shows the 200 $A^T$-residual norms with reorthogonalization.  It is interesting that for this distribution of singular values, they all converge at the same time.  The lower part of the figure has the 200 $A^T$ and $A$-residual norms.  The $A$-norms only reach accuracy below $10^{-7}$.  Table~\ref{tab:Diag} shows that not reorthogonalizing gives a big reduction in dot products.  For parallel computing, this might give a significant benefit.   For this particular singular value distribution, no extra copies appear even without reorthogonalization.

%%%%%%%%%%%%%%%%%%%%%%%%%%%%%%%%%%%%%%%%%%%%%%%%%%%%%%%%%%%%%%%%%%%%%%%%%%%%%%
%%%%%%%%%%%%%%%%%%%%%%%%%%%%%%%%%%%%%%%%%%%%%%%%%%%%%%%%%%%%%%%%%%%%%%%%%%%%

\begin{table}
\caption{Diagonal matrix with singular values from 1 to 100{,}000.  Compare methods.}
\label{tab:Diag}
\begin{center}
\begin{tabular}{|c||c|c|c|}  \hline
                &  GK(200,40) with      & PP(200)-GK        & PP(200)-GK          \\ 
                &  reorth ($rtol = 10^{-7}$)      & with reorth       & w/o reorth        \\ \hline \hline
cycles or iter's  &   12,685        & 1313 it's         & 1313 it's      \\ \hline
mvp's (thou's)  &   4580 cyc's      & 526               & 526            \\ \hline
dp's (thou's)   &   494,246         & 890               & 25            \\ \hline
v. op's (th's)  &   1,195,004       & 1888              & 158          \\ \hline
time            &   26.0 hours      & 4.4 minutes       & 3.3 minutes       \\ \hline
%PP(100)--Lanczos  &  300    &  Yes       &  \textcolor[rgb]{0.70,0.00,0.00}{28.4}        &   Finds all      \\ \hline
\end{tabular}
\end{center}
\end{table}

The other methods struggle with this matrix.  Polynomial preconditioned Lanczos loses all accuracy.  Even for much smaller versions of this matrix, PP-Lanczos does not give accurate results.  

Restarted Golub-Kahan is very slow to converge.  And for accurate results, it needs orthogonalization of both the $z_i$ and $w_i$ vectors.  For the test in Table~\ref{tab:Diag}, PP(200,40) is run with $rtol=10^{-7}$ for 30 singular values and takes 26 hours to converge.  This compares to three or four minutes for the PP-GK runs.  The distribution of singular values is too difficult for finding the small ones with a restarted method. 

Restarted GK(200,40) saves only 40 approximate right and left singular vectors at the restart, so it can only find 40 singular values.  
In contrast, since PP(200)-GK is not restarted, it actually finds many more singular values than requested.  When run 1313 iterations as in Table~\ref{tab:Diag} with reorthogonalization, the first 194 singular values have A-residual norm below $10^{-6}$, and the first 290 are below $10^{-4}$.  Additionally, the first 422 singular values are accurate to four decimal places.  So if one needs many singular values, polynomial preconditioned Golub-Kahan can be very useful.

Table~\ref{tab:Diag2} compares PP(d)-GK with degrees $d = 50, 100, 200, 300,$ and $400$, both with and without reorthogonalization.  Matrix-vector products are about constant, but the time goes down with higher degree polynomials.  When reorthogonalization is used, dot products are reduced as the degree of the polynomial increases.  Without reorthogonalization, dot products trend up for the highest degree polynomials because of the orthogonalization needed to find the GMRES polynomial.

\begin{table}
\caption{Diagonal matrix with singular values from 1 to 100{,}000.  Different degree polynomials are compared for PP-GK, both with and without reorthogonalization.}
\label{tab:Diag2}
\begin{center}
\begin{tabular}{|c||c|c|c||c|c|}  \hline
            &  \multicolumn{3}{c||}{PP-GK}  & \multicolumn{2}{c|}{PP-GK}          \\ 
            &  \multicolumn{3}{c||}{with reorth} & \multicolumn{2}{c|}{w/o reorth}          \\ \hline \hline
Degree      &   Time        & mvps          & dot prod's    &  Time     & dot prod's    \\ 
of $\phi$   &   (minutes)   & (thou's)      & (thou's)      &  (min's)  & (thou's)      \\\hline
50          &  177          & 510           & 13,014        &  168      &  17    \\ \hline
100         &  19.7         & 518           & 3371          &  16.5     &  13   \\ \hline
200         &  4.4          & 526           & 890           &  3.3      &  24   \\ \hline
300         &  2.5          & 533           & 443           &  2.3      &  48   \\ \hline
400         &  2.2          & 535           & 307           &  2.0      &  83   \\ \hline
%PP(100)--Lanczos  &  300    &  Yes       &  \textcolor[rgb]{0.70,0.00,0.00}{28.4}        &   Finds all      \\ \hline
\end{tabular}
\end{center}
\end{table}

{\it Example 3.} The matrix Landmark from SuiteSparse is size 71,952 by 2704.  It has 31 zero singular values.  We do not attempt to compute these singular values (essentially zero singular values may appear in the computation, but the residual norms do not become small).  There are two very small non-zero singular values at $9.21*10^{-12}$ and $3.43*10^{-11}$.  The rest of the singular values are between $5.59*10^{-8}$ and 5.69.  Polynomial preconditioned Golub-Kahan is implemented with a degree 100 polynomial requested.  One extra root is added for stability; this is in Step 1 of Algorithm~\ref{alg:PPGK}, but see~\cite[Algorithm 2]{PPGStable} (also~\cite[p.~A21]{PPArn}) for the details.  

\begin{figure}[t!]
\begin{center}
\includegraphics[width=4.25in]{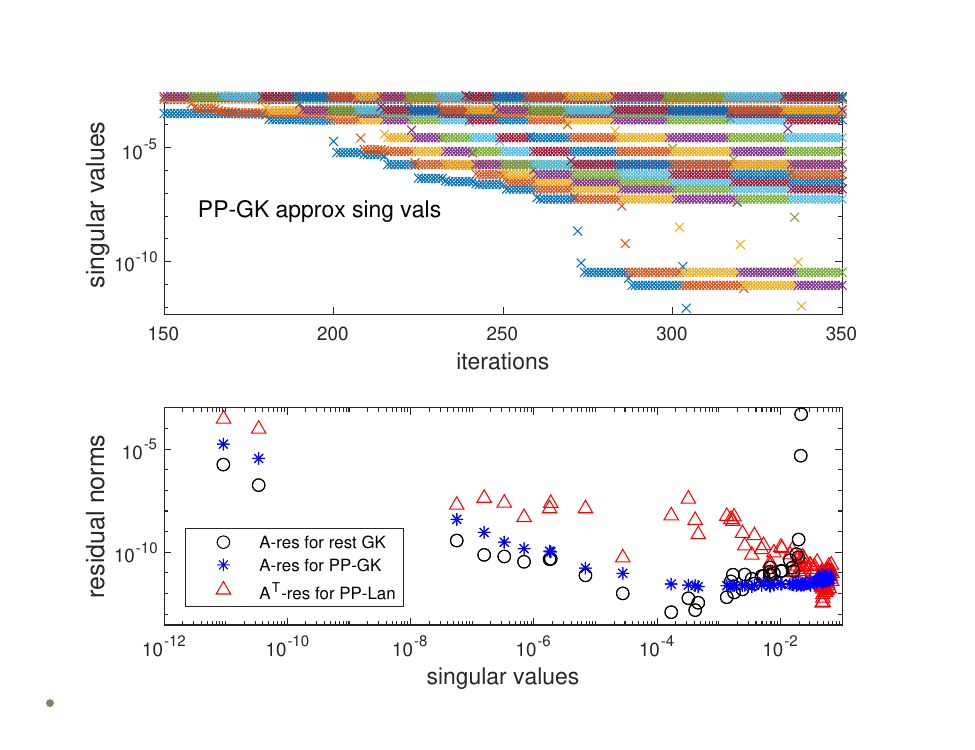}
\end{center}

\vspace*{-20pt}
\caption{\label{fig:Land} Landmark matrix of Example 3.  The top has the appearance of the smallest singular values.  The bottom has the accuracy of different methods at the end of their runs with 40 residual norms shown for restarted GK and 100 for polynomial preconditioned GK and Lanczos.  }
\end{figure}

The top part of Figure~\ref{fig:Land} has the smallest approximate singular values generated by PP(101)-GK plotted at every iteration with x markers.  
Some of the singular values above $3*10^{-5}$ have fully converged  before approximations to smaller ones begin to show up around iteration 200.  The smallest two non-zero singular values have approximations appear around iterations 250 and 270.  With the stopping test used in the previous two examples, the iteration would be ended before these smaller singular values are found.  We do not attempt to give a stopping test for this and the next example.

The lower half of Figure~\ref{fig:Land} shows the accuracy of the singular triplets developed by 350 iterations of PP(101)-GK, by PP-Lanczos with the same degree polynomial and same iterations, and by 400 cycles of restarted GK(100,40).  All methods use reorthogonalization.  Unlike the previous example, only one set of vectors needs to be reorthogonalized for restarted GK.  Residual norms for the 100 smallest approximate singular values are given for PP-GK and PP-Lanczos and 40 for restarted GK.  The smaller singular values are most accurate for restarted GK and least accurate for PP-Lanczos.  For all methods, the smallest singular values do not have small residual norms.  In fact, the product of the singular value and the residual norm is roughly constant for the smallest dozen singular values with both Golub-Kahan methods.  Table~\ref{tab:Land} show that PP-GK reduces the time by a factor of 20 compared to restarted GK.  It also shows why PP-GK needs the reorthogonalization for this matrix; the smallest singular values are not found in 350 iterations without it.

%%%%%%%%%%%%%%%%%%%%%%%%%%%%%%%%%%%%%%%%%%%%%%%%%%%%%%%%%%%%%%%%%%%%%%%%%%%%%%
%%%%%%%%%%%%%%%%%%%%%%%%%%%%%%%%%%%%%%%%%%%%%%%%%%%%%%%%%%%%%%%%%%%%%%%%%%%%

\begin{table}
\caption{Landmark matrix. Compare restarted Golub-Kahan with polynomial preconditioned Golub-Kahan.}
\label{tab:Land}
\begin{center}
\begin{tabular}{|c||c|c|c|}  \hline
                &  GK(200,40)       & PP(101)-GK         & PP(101)-GK       \\ 
                &  with reorth      & with reorth       & w/o reorth        \\ \hline \hline
cycles or iter's  & 400 cyc's       & 350 it's          & 350 it's          \\ \hline
time            &  12.9 minutes     & 39 seconds        & 34 seconds        \\ \hline
results         &  Find all small   & Find all small    &  Miss the 10 smallest                 \\
                &  singular values  & singular values   &  singular values     \\ \hline
\end{tabular}
\end{center}
\end{table}

{\it Example 4.} We next consider the Maragal7 from SuiteSparse.  It is size 46,845 by 26,564 with a null space of dimension 5721.  See Table~\ref{tab:Maragal} for some testing results.  We first try a $\phi$ polynomial of original degree 50 that has three added roots for stability.  PP(53)-GK is run for 1000 iterations.  This takes just over two minutes.  Remarkably, this finds all 484 of the smallest non-zero singular values with $A^T$-residual norms below $4*10^{-10}$.  

If a degree 100 polynomial is requested, 34 extra roots are added for stability, so the $\phi$ polynomial ends up degree 134.  With this, PP-GK is run for 500 iterations.  This uses more matrix-vector products than the degree 53 polynomial, but it has less reorthogonalization expense and so takes about half a minute less time.  

For restarted Golub-Kahan, we try GK(200,60) for 1200 iterations with the goal of finding 50 small singular values.  As in Example 2, even with reorthogonalization of the $z_i$ vectors, restarted Golub-Kahan loses accuracy as the iteration proceeds.  As with that example, we add reorthogonalization of also the $w_i$ vectors.  Then the accuracy improves from below $2*10^{-3}$ to below $2*10^{-13}$ for the first 50 singular values.  However, the time required is about 50 times greater than for the PP-GK runs.  Also, restarted GK finds far less approximate singular values than the 484 from PP(53)-GK.  Note that GK(200,60) needs the 1200 cycles.  If it is stopped at 1000 cycles, one of the smallest 50 singular values is missing, but it appears and is accurate by 1200. 

% I am thinking that this is not interesting enough:
% Interestingly, if this was stopped at 1000 iteration, it appears to be finished, but there is one singular value missing that comes later.

\begin{table}
\caption{Maragal7 matrix of Example 4. }
\label{tab:Maragal}
\begin{center}
\begin{tabular}{|c||c|c|c|c|}  \hline
                &  GK(200,60)       &  GK(200,60)       & PP(53)-GK         & PP(134)-GK    \\ 
                &  reorth $z_i's$   & reorth both       & w/ reorth         & w/ reorth     \\ \hline \hline
cycles or iter's & 1200 cyc's       &   1200 cyc's      & 1000 it's         & 500 it's      \\ \hline
time (min's)    & 68                & 104               & 2.2               & 1.7           \\ \hline
mvp (thou's)    & 409               & 409               & 106               & 134           \\ \hline  
dot pr's (thou's) & 22,407          & 44,333            & 537               & 136           \\ \hline  
%vops (thou's)  &  73878            & 117,730           & 1156              & 312      \\ \hline  
accuracy (1st 50) & $2*10^{-3}$     & $2*10^{-13}$      & $3*10^{-10} $     & $2*10^{-10}$    \\   \hline

\end{tabular}
\end{center}
\end{table}

\section{ Large Singular Values}

Here we consider computing some of the largest singular values.  This and the next paragraph discuss some differences between the large and the small singular value problems.  The large singular values may be much easier to find.  The spectrum of $A^T A$ has squares of the singular values of $A$, and this separates out the large values.  Therefore, polynomial preconditioning may not be as important for finding the large singular values.  While it will generally reduce vector operations, matrix-vector products may increase.  Polynomial preconditioning will be especially useful if restarting is needed for standard Golub-Kahan iteration due to limited storage.  

The second difference for polynomial preconditioning of large singular values compared to small ones is that a different type polynomial is needed for Golub-Kahan.  For small singular values, the $\phi$ polynomial comes from GMRES (it is $1-\pi$, where $\pi$ is the GMRES residual polynomial).  It has value zero at the origin and is approximately one over the rest of the spectrum of $A^TA$.  A shifted GMRES can be used to find a version of this polynomial that is zero at the shift.  However, this polynomial cannot used for the $p$ polynomial that is needed for our PP-GK algorithm.  This is because the implementation requires $\phi(0)$ to be 0.   
The shifted GMRES polynomial can be used for polynomial preconditioned Lanczos. 
While the poorer roundoff error properties of Lanczos are still a concern, this may not be as important for the generally easier large singular value problem.

We now give our approach for polynomial preconditioned Golub-Kahan for large singular values.  Because the GMRES polynomial cannot be used, we design Chebyshev polynomials~\cite{Sa03,Sa11} to be zero at the origin and large at the large eigenvalues of $A^TA$.  
Let $T(\alpha)$ be a standard Chebyshev polynomial of odd degree that is minus one at -1 and one at 1.  We use this to create our $\phi$ polynomial:
\begin{equation}
    \phi(\alpha) = 1 + T\left(\frac{2 \alpha}{\delta}  - 1\right).
\end{equation}
This $\phi$ is zero at the origin and oscillates in magnitude between 0 and 2 over the interval $[0 \ \delta]$ with value 2 at $\delta$.  Then it increases rapidly after $\delta$.  

The key is to choose $\delta$ so that this polynomial separates out the large eigenvalues of $A^T A$ from the others.  We consider two factors for this.  First, $\phi$ needs to be larger than 2 over the zone of desired large values.  Second, $\frac{\phi'(\alpha)}{\phi(\alpha)}$ should be large for this zone, because this shows how the polynomial preconditioning relatively spreads out these large values.
This quantity is generally maximized by having $\delta$ far to the right, but going too far right can make the polynomial below 2 for some of the desired zone.  
 In the algorithm that follows, the percent of the range of singular values that is desired needs to be specified.  The algorithm estimates the overall range of the singular values squared from the harmonic Ritz values.  This is in Step 3, where we look at what the largest eigenvalue of $A^TA$ would be if the maximum harmonic Ritz value was the largest root of a Chebyshev polynomial of the same degree for that spectrum.   Step 4 uses this to give the lower bound of the range of singular values squared based on the percent of the singular value range requested.  This lower bound is adjusted slightly down in Step 5 to conservatively give a $\delta$.  Then the roots are found for $\pi = 1 -\phi$ based on this $\delta$.  The $p$ polynomial is implemented using these roots, as polynomials from GMRES were implemented.    
% Started to say this, but it is not true, right?  Could implement phi, but p is not clear with standard Cheby:  Implementing with a more standard Chebyshev recurrence would also be possible.  

\begin{algorithm}[h!]
\caption{The Polynomial for Large Singular Values }
\label{alg:LargeSing}
\begin{algorithmic}[1]
\State Give the desired zone of large singular values.  Specifically, let $per$ be the percent of the overall range of singular values that is targeted.  Choose the $\phi$ polynomial of degree $d$, with $d$ odd.   
\State Apply GMRES for $d$ iterations to $A^TAx=A^Tb$, for a random $b$.  Find the largest harmonic Ritz value, $rb$.
\State Let $eb = rb * \Bigl(\frac{2* rb}{1-cos(\frac{(d-.5) \pi}{d})}\Bigr)$ be an estimate of the largest eigenvalue of $A^TA$.  \State Let $ lb = (1-per)^2 eb $ be an estimated lower boundary of the desired zone of eigenvalues of $A^T A$. 
%  I think it is OK.  %  \textcolor{red}{Comment: I think you have a typo here. $eb$ should be everything but the $\theta_d$. Correct me if i am wrong but from what i have been able to follow, i think there should be no multiplication by $\theta_d$}
\State Let $\delta =  (1 - 0.25/d) * lb $ be the upper bound of the zone the Chebyshev polynomial equioscillates over. %  Good.   \textcolor{red}{Comment: if $per = 0.10$ then the lower boundary of the desired zone of eigenvalues of $A^TA$ is $0.9^2e_b=0.81e_b$. But notice $0.81e_b<\delta=0.95e_b$. This means that eigenvalues in $[0.81e_b, 0.95e_b]$ belong in the desired zone but are still inside the Chebyshev oscillatory interval (so they are not all significantly larger than 2 like we want). Should we instead take $\delta=\gamma (1-per)^2eb$ with $\gamma$ close to $1$ (like $\gamma = 0.99$). I think this better puts the Chebyshev cutoff just to the left of the desired zone.}
%\State (Optional) Compute $\phi(eb)$ and if the value is below 4, move $\delta$ to $0.90 * eb$ and try again.
\For{$j=1:d$} %  Yes, thanks.  \textcolor{red}{Comment: Looking at the MATLAB implementation, it should be $j=1:d-1$ or else we change in $\theta_j$ below the $``j+0.5"$ to $``j-0.5"$}
\State $\theta_j = \frac{\delta}{2} \big(1 + cos(\frac{(j-.5) \pi}{d}) \big) $
\EndFor
\State The $\theta_j$ values are roots of a Chebyshev $\pi$ polynomial that defines a corresponding $p$ polynomial for PP-GK.  Apply $p$ with Algorithm~\ref{Alg:PAtimesv}.

\end{algorithmic}
\end{algorithm}

%NEED to install the stopping test including shortcut residuals.  BUT, should the test be for a certain number of large singular values or should it be for the ZONE specified ???????????????????????  (Nope, decided to punt on stopping test for this.)

\begin{figure}[t!]
\begin{center}
\includegraphics[width=4.25in]{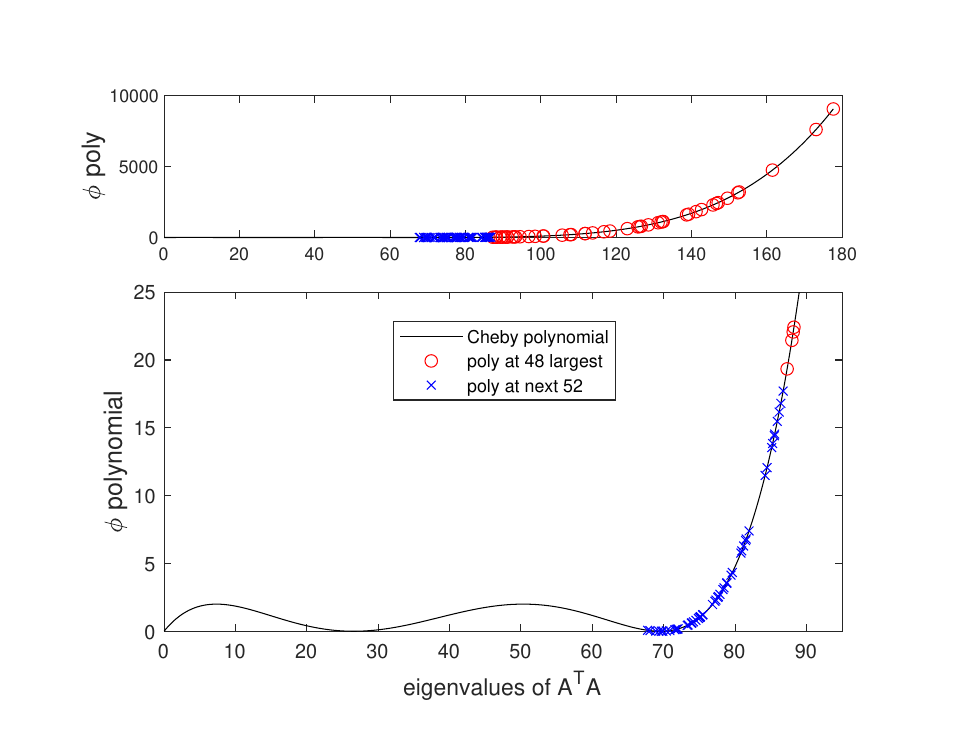}
\end{center}

\vspace*{-20pt}
\caption{\label{fig:MarLarge} Maragal7 matrix for Example 5.  The top has the Chebyshev $\phi$ polynomial of degree 5 over the spectrum of $A^TA$.  The red circles are the polynomial values at the largest 48 eigenvalues (singular values squared) which correspond to the top 30 percent of the singular values of $A$.  The next 52 are marked with blue x's.  The lower part of the figure has a close-up of the smaller half of the spectrum.  The polynomial oscillates between 0 and 2 over the interval {\rm [0 $\delta$]} with $\delta = 76.9$. }
\end{figure}

{\it Example 5.} We test finding large singular values of the matrix Maragal7 from the previous example.  The goal is to compute the ones in the top $30\%$ of the range of singular values.  This is 48 singular values, from 9.34 to 13.33.  Polynomial preconditioned Golub-Kahan only needs low degree polynomials, because finding the large singular values is much easier than the small ones.  The top part of Figure~\ref{fig:MarLarge} shows the degree five Chebyshev $\phi$ polynomial found from Algorithm~\ref{alg:LargeSing}.  It is graphed over the range of the spectrum of $A^TA$, so over the squares of the singular values of $A$.  The lower part of the figure has a closeup of the part of this polynomial evaluated below 90.  Note that the algorithm gives $\delta = 76.9$, so the polynomial oscillates between 0 and 2 over the range [0 76.9].  For both parts of the figure, the values of the polynomial at the 48 largest eigenvalues of $A^TA$ are marked with red circles.  The next 52 have blue x's.  The top 75 eigenvalues have polynomial values above 2.  If the iteration is run long enough, then these 75 values are computed (this takes 139 iterations for residual norms below $10^{-10}$).  Values below this cannot be found with this polynomial, because they are mapped into the crowd of other values below 2.  The smallest eigenvalue that corresponds to the desired top $30\%$ of singular values is at 87.28 (as mentioned above, the singular value is 9.34).  The polynomial has value $\phi(87.28) = 19.3$, so the desired eigenvalues are at or above this and are well separated from the majority of values that are mapped between 0 and 2.  In fact, this seems to be better separation than is necessary.  However, the number of iterations only goes down by three if Step 5 of the algorithm is changed to the less conservative $\delta = lb$ (then $\delta = 80.9$ and $\phi(87.28) = 8.9$).  

%Talk about stopping test (lack of) somewhere   NOT SURE what I was talking about here.

Table~$\ref{tab:MarLarge}$ has a comparison of regular Golub-Kahan to the polynomial preconditioned version using degree 5 and 9 polynomials.  Regular Golub-Kahan is applied without restarting, because of the easier problem.  This makes reorthogonalization less necessary.  Regular Golub-Kahan with reorthogonalization takes less matrix-vector products than PP-GK, but more time.  Regular GK runs faster without reorthogonalization, but then one has the task of sieving out the singular values from the extra copies that appear.  After 435 iterations, there are 121 extra values mixed in with the 48 desired singular values (also due to roundoff, many left singular vectors do not have norm one).  Note in the table that the daxpy's are much higher than the dot products, because of combining 435 vectors to form the singular vectors at the end.
PP-GK with reorthogonalization seems to be the best approach for this problem.  Without reorthogonalization more iterations are needed so the time is not substantially improved.  Also, many non-accurate values are mixed in with the good values.

%%%%%%%%%%%%%%%%%%%%%%%%%%%%%%%%%%%%%%%%%%%%%%%%%%%%%%%%%%%%%%%%%%%%%%%%%%%%%%
%%%%%%%%%%%%%%%%%%%%%%%%%%%%%%%%%%%%%%%%%%%%%%%%%%%%%%%%%%%%%%%%%%%%%%%%%%%%

\begin{table}
\caption{ Example 5.  Large singular values are computed for the Maragal7 matrix.  Standard Golub-Kahan without restarting is implemented with and without reorthogonalization.  Polynomial preconditioned Golub-Kahan with reorthogonalization has degree 5 and 9 polynomials.  }
\label{tab:MarLarge}
\begin{center}
\begin{tabular}{|c||c|c||c|c|}  \hline
                &  GK               &  GK               & PP(5)-GK          & PP(9)-GK      \\   
                &  w/ reorth        & w/o reorth        & w/ reorth         & w/ reorth  \\   \hline \hline  
iter's          & 225               & 435               & 82                & 67                \\ \hline
time (sec's)    & 2.3               & 1.5               & 0.92              & 1.1             \\ \hline
mvp             & 554               & 974               & 940               & 1342     \\ \hline  
dot pr's (thou's) & 26.5            & 1.1               & 4.0               & 2.8    \\ \hline  
vops (thou's)  &  76.1              & 47.5              & 16.4              & 12.5      \\ \hline  
%accuracy (1st 50)   & 2*10^{-3}     & 2*10^{-13}        & 3*10^{-10}        &  2*10^{-10}    \\   
%\hline

\end{tabular}
\end{center}
\end{table}

%PROBLEM WITH RESULTS in Tables.  For non-reorthog, depends on nsv and k, since compute the vectors.  Especially vops, but some dp's.  But could use shortcuts instead and save!!!!!!!!!!!!

%Without PP and reorthog, largest singular values have many extra copies.  Singular values of $B_{j+1,j}$ give 11 copies of the largest and 10 of the next largest.  And need to orthogonalize the right and left singular vectors computed at the end.

%NOTE: why now 4.7 second without reorthog????????  The old program still gives the lower time, so what is tripling the time in the new program????????????????
%OK, it is the stopping test.  I reckon doing the SVD of the bidiagonal that gets to size 435 at every iteration adds up.  

{\it Example 6.} In this example, the large singular values are computed for the Landmark matrix from Example 3.  The top $5\%$ of the range of singular values is requested, which is 47 values.  Table~\ref{tab:LandLarge} compares methods as in the previous example.  Polynomial preconditioning gives a faster method than regular Golub-Kahan with reorthogonalization.  If regular GK is applied without reorthogonalization, the time is similar to the preconditioned methods, but as mentioned, there is the extra task of separating accurate singular values from the many extra values that are produced.

\begin{table}
\caption{ Example 6. Large singular values of the Landmark matrix are found by GK with and without reorthogonalization.  PP-GK is implemented with reorthogonalization and with two polynomial degrees.  }
\label{tab:LandLarge}
\begin{center}
\begin{tabular}{|c||c|c||c|c|}  \hline
                &  GK               &  GK               & PP(5)-GK          & PP(9)-GK      \\   
                &  w/ reorth        & w/o reorth        & w/ reorth         & w reorth  \\   \hline \hline  
iter's          & 380               & 505               & 106               & 76                \\ \hline
time (sec's)    & 5.9               & 1.3               & 1.2               & 1.1             \\ \hline
mvp             & 864               & 1114              & 1180              & 1504      \\ \hline  
dot pr's (thou's) & 74.1            & 1.2               & 6.3               & 3.5       \\ \hline  
vops (thou's)  &  187               & 55.0              & 23.5              & 14.8       \\ \hline  
%\hline

\end{tabular}
\end{center}
\end{table}

We conclude this section by noting that Chebyshev polynomials could also be used for finding small singular values.  A Chebyshev polynomial can be adapted to give a $\phi$ that is zero at the origin and near one over the rest of the spectrum (similar to the $\phi$ polynomial from GMRES that was used for small singular values).  However, then there is some extra work to decide on the interval for this polynomial.  Meanwhile, the GMRES polynomial adapts automatically to the spectrum of $A^TA$.  This includes adapting to gaps in the spectrum.  This is why the GMRES polynomial was chosen for small singular values, but comparison could be worthwhile.

%\subsection{Other polynomials}   probably won't have both this subsection and the similar titled one in previous section
%Also, if we do enough on this, it could become its own section and apply to both sing vals and LSQR.
%We could compare to building a polynomial that is an approximation for $A^{-1}$ and then implement as for standard LSQR.  This way the polynomial could be one of our standard GMRES polynomial preconditioners, though it would only work for square matrices.  
%Could also try square root polynomials as developed in the functions of matrices project (Hayden) - would be square root of a poly for A*A.  Then again could use standard G-K, but with possibly more difficult checking of residual norms.

\section{Conclusion}

Computing small singular values of a large matrix is difficult because the eigenvalues of $A^TA$ control the convergence of Krylov methods such as the Golub-Kahan iteration.  These eigenvalues are squares of the singular values, so the small ones tend to be poorly separated.    
Here we introduce a polynomial preconditioned version of Golub-Kahan algorithm that improves this separation.
A polynomial $p$ is determined so that $p(A^TA) \approx (A^TA)^{-1} $.  This $p$ is found from GMRES and applied using the roots of the GMRES residual polynomial.  Polynomial preconditioning is implemented in Golub-Kahan by orthogonalizing the left vectors with respect to the standard inner-product, but the right vectors use the $p(A^TA)$ inner-product.  Shortcut singular value residual norms can be monitored as the iteration proceeds.

The preconditioning cuts down on the number of iterations.   This gives less need for restarting.  In fact, polynomial preconditioned Golub-Kahan is not restarted for the experiments in this paper.  Restarting both slows convergence and makes reorthogonalization necessary.  

Experiments show that polynomial preconditioned Golub-Kahan can converge much faster than standard restarted Golub-Kahan.  For instance, with the Maragal7 matrix of Example 4, polynomial preconditioned Golub-Kahan can accurately find the 484 smallest singular values and vectors in about $2\%$ of the time that standard restarted Golub-Kahan needs to find 50 of them.  This makes computing difficult small singular values much more practical.  Also, there is a dramatic reduction in dot products, so this is potentially  useful for parallel computing.

A method for large singular values is also given.  It has a shifted and scaled Chebyshev polynomial.  The $\phi(\alpha) = \alpha p(\alpha) $ polynomial is large at the large singular values and compresses the rest of the spectrum of $A^T A$.  The $p$ polynomial for preconditioning is implemented using roots (as was the GMRES p polynomial).  

Future work will include developing a polynomial preconditioned version of LSQR for solving large least squares problems.  We also plan to investigate finding the polynomial for small singular values with MinRes~\cite{PaSa,Sa03} instead of GMRES.  Theoretically they are equivalent, but roundoff error causes the MinRes polynomial to have extra roots that are copies of outstanding eigenvalues of $A^TA$.  This at least partly accomplishes the stability control of adding copies of roots that was needed in some of the testing.  The MinRes polynomial is also cheaper to generate for high degrees, because it does not have the full orthogonalization of GMRES.  In particular, dot products are cut way down.

\bibliographystyle{siam}
\bibliography{morgan}
% \bibliography{Kingsley}

\newpage

\end{document}